\documentclass[11pt,reqno]{amsart}
\usepackage[utf8]{inputenc}
\usepackage[T1]{fontenc}
\usepackage{amssymb, amsmath, amsthm,amsfonts}

\usepackage{mathrsfs,mathtools}
\usepackage[alphabetic,backrefs,lite,initials]{amsrefs}

\usepackage[colorlinks=true]{hyperref}
\hypersetup{citecolor=blue, linkcolor=blue}
\numberwithin{equation}{section} 

\usepackage[capitalise]{cleveref}
\usepackage{amscd} 
\usepackage{fullpage}
\usepackage{stmaryrd}
\usepackage[all]{xy} 
\usepackage{MnSymbol}
\usepackage{multirow} 
\usepackage{array}
\usepackage{faktor}
\usepackage[shortlabels]{enumitem}
\usepackage{xcolor}
\usepackage{tikz}
\usepackage{tikz-cd}

\title{On ranks of Jacobians of twists of hyperelliptic curves}
\author{Stephanie Chan}
\address{Department of Mathematics, University College London, Gower Street, London, WC1E 6BT, United Kingdom}
\email{stephanie.chan@ucl.ac.uk}
\author{Seoyoung Kim}
\address{University of Basel, Department of
Mathematics and Computer Science,
Spiegelgasse 1,
4051 Basel,
Switzerland}
\email{seoyoung.kim@unibas.ch}

\author{Elvira Lupoian}
\address{IRMAR, Universit{\'e} de Rennes 1, Rennes, France}
\email{elvira-ludovica.lupoian@univ-rennes.fr}

\author{Riya Parankimamvila Mamachan}
\address{
Faculty of Science and Engineering,
Algebra — Bernoulli Institute,
Nijenborgh 9,
9747 AG Groningen,
The Netherlands
}
\email{r.parankimamvila.mamachan@rug.nl}
\author{Tian Wang}
\address{Max Planck Institute for Mathematics, Vivatsgasse 7, 53111 Bonn,
Germany}
\email{tianwmath@gmail.com}
\author{Zoé Yvon}
\address{Institut de Mathématiques de Marseille (UMR 7373) Site Sud,
Campus de Luminy Case 930 13288 MARSEILLE Cedex 9}
\email{zoenovy@free.fr}

\crefname{equation}{}{}
\crefname{figure}{{\sc Figure}}{{\sc Figure}}
\crefname{subsection}{Subsection}{Subsections}
\Crefname{defn}{Definition}{Definitions}

\DeclareMathOperator{\End}{End}
\DeclareMathOperator{\Hom}{Hom}
\DeclareMathOperator{\Mor}{Mor}

\DeclareMathOperator{\Gal}{Gal}
\DeclareMathOperator{\rank}{rank}

\DeclareMathOperator{\PGL}{PGL}
\DeclareMathOperator{\Tr}{Tr}

\newcommand{\Q}{{\mathbb Q}}
\newcommand{\Z}{{\mathbb Z}}

\theoremstyle{plain}
\newtheorem{theorem}{Theorem}[section]
\newtheorem{proposition}[theorem]{Proposition}
\newtheorem{lemma}[theorem]{Lemma}
\newtheorem{corollary}[theorem]{Corollary}
\newtheorem{example}[theorem]{Example}

\theoremstyle{definition}
\newtheorem{defn}[theorem]{Definition}

\theoremstyle{remark}

\newtheorem{remark}[theorem]{Remark}
\begin{document}

\begin{abstract}
In this paper we study examples of hyperelliptic curves whose quadratic twists have rank at least $2$. Following the method established by Stewart and Top for elliptic curves, we construct hyperelliptic curves such that certain $\Q(t)$-quadratic twists have $\Q(t)$-rank at least $2$, and we count the number of twists over $\Q$ obtained by specialisation. Moreover, we give lower bounds on the number of fibres whose rank is at least the $\Q(t)$-rank of the generic fibre.
\end{abstract}

\maketitle

\section{Introduction}

Let $A$ be an abelian variety defined over $\Q$. By the Mordell--Weil theorem, the group $A(\Q)$ of rational points is finitely generated, that is, $A(\Q)\simeq A(\Q)_{\mathrm{tors}} \oplus \Z^{\rank_{\Q}(A)}$, where $A(\Q)_{\mathrm{tors}}$ is the finite \textit{torsion} subgroup and the non-negative integer $\rank_{\Q}(A)$ is the \textit{rank} of $A(\Q)$. For general abelian varieties, both the torsion subgroup and the rank remain poorly understood. In the case of elliptic curves, Mazur's classical work \cite[Theorem 8]{MazurTorsion1} completely determines the possible torsion subgroups over $\Q$, whereas the rank remains elusive. A heuristic of Park, Poonen, Voight, and Wood \cite[\S 1.1]{boundheur} predicts that $\rank_{\Q}(E)\leq 21$ for all but finitely many elliptic curves $E/\Q$. On the other hand, building on earlier work \cites{elkies2020new}, Elkies, Klagsbrun, and Li (see \cite{Duj}) recently found an elliptic curve over $\Q$ of rank at least $32$.

% The known elliptic curve with the largest rank defined over $\Q$ is of rank at least $32$, found by Elkies, Klagsburn, and Li \cite{Duj}. 
% %\cite{Duj,elkies2020new} is of rank at least $29$, found by Elkies and Klagsbrun in 2024. 

There seems to be no known conjecture analogous to \cites{boundheur} for the ranks of the Jacobians of hyperelliptic curves of genus $g>1$. Computational data by Sutherland \cite{Sutherlandgenus} shows that, among hyperelliptic curves with absolute discriminant at most $10^6$ (resp.\ $10^7$), about $95.68\%$ (resp.\ $92.52\%$) of genus $2$ (resp.\ $3$) curves have Jacobians of analytic rank at most $2$ (resp.\ $3$).

There have been many attempts in the literature to construct families of hyperelliptic curves of various genera whose Jacobians have high Mordell--Weil rank. For example, Shioda's general construction in \cite[Theorem 5]{Shioda1} yields hyperelliptic curves of genus $g$ with Jacobians of rank at least $4g+7$ for each $g\geq 1$. Moreover, Suresh in \cite[Corollary 1.6]{SA} constructed infinitely many hyperelliptic curves of genus $g\geq 8$ such that $g\equiv 2 \pmod{3}$ with Jacobians of rank at least $4g+15$, which is the best known record in this context.

\subsection{Ranks of twists of elliptic curves}
Statistically, Goldfeld's conjecture \cite{Goldfeld} predicts that the analytic rank of the quadratic twists of an elliptic curve over $\Q$ is almost always $0$ or $1$ with equal probability. Smith \cite{Smith1,Smith2} proved that for a generic elliptic curve over $\Q$, for example when it has no rational $2$-torsion, the proportion of quadratic twists with rank at least $2$ tends to $0$. Thus, one expects elliptic curves of rank at least two to be rare. Stewart and Top \cites{ST} used an interesting approach to produce many high-rank elliptic curves within twist families.

Let $E:y^2 = f(x)$ be an elliptic curve over $\mathbb{Q}$. A \textit{$k$-twist} of $E$ is an elliptic curve $E'$ over $\mathbb{Q}$ which is isomorphic to $E$ over a number field of degree dividing $k$. 

We first consider the case $k=2$, namely \textit{quadratic} twists of elliptic curves. The quadratic twist $E_d$ of $E$ by a square-free integer $d$ is the elliptic curve given by the affine equation $dy^2 = f(x)$. We write 
\[S_f(T,r)\coloneqq\{d\in\Z: d\text{ square-free},\ \vert d \vert \le T,\ \rank_{\Q}(E_d)\geq r\}.\] 

Stewart and Top give a lower bound for $\vert S_f(T,r)\vert$ for various families of elliptic curves and values of $r$. Their first result focuses on generic elliptic curves and $r =2$. 

\begin{theorem}[{\cite[Theorem 3]{ST}}] \label{generalquadratictwist} Let $a,b \in \Q$ be such that $ab(4a^3 + 27b^2) \ne 0$. There exist positive constants $T_0$ and $c_0$, depending only on $a$ and $b$, such that for all $T\ge T_0$, 
\[\vert S_{x^3 + ax+b} (T, 2) \vert \ge \frac{c_0T^{\frac{1}{7}}}{(\log T)^2}.\]
\end{theorem}

The advantage of this result is that it applies to most elliptic curves over $\Q$. However, the lower bound is not expected to be optimal, and in \cite[Section 8]{ST}, Stewart and Top improved it for special families of elliptic curves. In particular, they obtained improved lower bounds for families of elliptic curves defined by the following cubics: 
\begin{enumerate}
 \item $f_1(x) = x^3 - (a^2 + ac + c^2)x + b$ with $a,b,c \in \Q$ such that $a$ and $c$ are not both $0$, and $-4(a^2 + ac+ c^2)^3 + 27b^2 \ne 0$;
 \item $f_2(x) =ax^3 + bx^2 + bx + a $ with $a,b \in \Q$ such that $a(3a-b)(a+b) \ne 0$.
 \end{enumerate}
\begin{theorem}[{\cite[Theorems 4, 5]{ST}}]\label{QT2} For $i\in\{1,2\}$, there exist positive constants $T_0$ and $c_{i}$, depending only on the coefficients of $f_{i}$, such that for all $T\geq T_0$, 
 \[\vert S_{f_{i}}(T,2) \vert \ge
 \begin{cases}
 c_1T^{\frac{1}{4}}&\text{if }i=1,\\
 c_2T^{\frac{1}{3}}&\text{if }i=2.
 \end{cases}\]
\end{theorem}

The general method allowed Stewart and Top to also consider families of elliptic curves for which many quadratic twists have rank at least $3$. 
\begin{theorem}[{\cite[Theorem 6]{ST}}]\label{QT3} Let $a \in \Q \setminus \{ 0, 1, -1\}$, and define $f(x) = x(x-1)(x - (\frac{a^2 + 1}{2a})^2)$. There exist positive constants $T_0$ and $c_0$, depending only on $a$, such that for all $T \ge T_0$,
\[\vert S_f(T,3) \vert \ge c_0T^{\frac{1}{6}}.\]
\end{theorem} 

They further investigate higher degree twists of elliptic curves, namely cubic twists of $x^3+y^3=1$ with $j$-invariant $0$ (see \cite[Theorem 7]{ST}), quartic twists of $y^2=x^3+x$ with $j$-invariant $1728$ (see \cite[Theorem 8]{ST}), and sextic twists of $y^2=x^3+1$ with $j$-invariant $0$ (see \cite[Theorem 9]{ST}). We discuss alternative families of cubic and sextic twists in \Cref{sec:cubtwists}.

\subsection{Main results} 
Recently, Jacobians of hyperelliptic curves arising from families of twists with positive Mordell--Weil rank have been studied in, for example, \cite{JTU, Petersen, KM2025, SS2025}. The aim of this paper is to extend \Cref{generalquadratictwist}, \Cref{QT2}, and \Cref{QT3} to Jacobians of hyperelliptic curves by combining geometric constructions of $\Q(t)$-twists of positive rank with quantitative counting of power-free values of binary forms \cites{ST, SX}. Since the Chow trace of the Jacobian of any non-trivial quadratic twist over $\Q(t)$ vanishes by \Cref{chowlemma}, all of our specialisation bounds are unconditional.

Throughout this paper we use the following notation and conventions. A \textit{hyperelliptic curve} $X$ of genus $g \ge 2$ over a field $K$ of characteristic not $2$ will be the smooth projective curve with affine model $y^2 =f(x)$ where $f(x) \in K[x]$ is square-free of degree $2g+1$ or $2g+2$. In our work, $K$ is typically $\Q$ or $\Q(t)$. We write $J_X$ for the Jacobian variety of $X$, and $\rank_K(J_X) \coloneqq \rank(J_X(K))$ for the Mordell--Weil rank of $J_X(K)$.
The \textit{quadratic twist} of $X$ by a non-zero element $d \in K^\times$ is the hyperelliptic curve $X_d$ with affine model $dy^2 = f(x)$. 

For a hyperelliptic curve $X$ over $\Q$ with affine model $y^2 = f(x)$, we denote by $S_f(T,r)$ the set of square-free integers $d$ with $\vert d \vert \le T$ such that $\rank_{\Q}(J_{X_d}) \ge r$. Following Stewart and Top, we give lower bounds for $\vert S_f(T,r)\vert$ for various families of hyperelliptic curves. 

Our first main results concern two families of genus $2$ curves. 
 
\begin{theorem}[\Cref{genus2eg1}]\label{intro:genus2eg1}
 Let $a,b \in \Z$ be such that $a \ne b $, $a,b \ne 0,1$, and $ab =c^2$ for some $c \in \Z \setminus \{ \pm 1 \}$. Define $f(x) = x(x-1)(x-a)(x-b)(x -ab)$. There exist positive constants $T_0$ and $c_0$, depending only on $a$ and $b$, such that for all $T \ge T_0$, 
 \[
 \vert S_f(T,2 )\vert \ge c_0T^{\frac{1}{3}}.
 \]
 \end{theorem}

\begin{theorem}[\Cref{genus2eg2}]\label{intro:genus2eg2}
 Let $a,b,c \in \Z $ be such that $a\neq 0$, $a$ is square-free, and $f(x) = ax^5 + bx^4 + cx^3 + cx^2 + bx +a$ has distinct roots and $f(x)/(x+1)$ is reducible over $\Q$. Then there exist positive constants $T_0$ and $c_0$, depending only on $a,b,c$, such that for all $ T \ge T_0$,
 \[\vert S_f(T,2) \vert \ge c_0 T^{\frac{1}{5}}.\]
 \end{theorem}

Our examples are highly symmetrical, which allows us to construct explicit $\Q(t)$-points on the twisted curves and prove their linear independence in the Jacobian. This approach generalises to higher genus curves. In particular, we study families of palindromic hyperelliptic curves.

\begin{theorem}[\Cref{prop:palindromic3,prop:rank13}]\label{intro:palindromic3}
Let $a,b\in\mathbb{Z}$ be such that $a\neq 0$ is square-free and $(b-3a)(a+b) \neq 0$, and let $f(x)=ax^3 + bx^2 + bx +a$. Consider the genus $5$ hyperelliptic curve $X:y^2=f(x^4)$. Suppose that at least one of the following holds:
\begin{enumerate}[(i)]
\item One of $(b-3a)(a+b)$, $-(a+b)a$, $(3a-b)a$ is a rational square and set $r = 6$;
\item $(3a-b)/(4a) = m^4$ for some $m \in \Q^\times \setminus \{\pm 1\}$ and set $r = 7$.
\end{enumerate}
Then there exist positive constants $T_0$ and $c_0$, depending only on $a$ and $b$, such that for all $T \ge T_0$,
\[
\vert S_{f(x^4)}(T,r)\vert\ge c_0 T^{\frac{1}{6}}.
\]
Furthermore, for $(a,b) = (1,-33)$, so that $f(x) = x^3 - 33x^2 - 33x + 1$, we have for all $T \ge T_0$,
\[
\vert S_{f(x^4)}(T,11)\vert \ge c_0 T^{\frac{1}{6}}.
\]
\end{theorem} 

Finally, combining Petersen's construction \cite[Theorem 7.4]{Petersen} for curves with permutable roots with binary form counting, we obtain unconditional bounds for families of curves of arbitrary genus $n \ge 2$.

\begin{theorem}[\Cref{thm:second-pal}]\label{intro:second-pal}
Let $n\geq 2$ be an integer. Let $s_1,\dots,s_n$ be distinct integers not equal to $0$ or $\pm 1$ such that $s\coloneqq\prod_{i=1}^{n}s_i$ is square-free and odd, and every prime $p$ dividing $s$ satisfies $p>4n-1$. Let 
 \[f(x)= (x+1)(x-s_1)(x-1/s_1)\cdots(x-s_n)(x-1/s_n)\] 
 and let $X$ be the hyperelliptic curve of genus $n$ with affine model $y^2 =f(x)$. Then there exist positive constants $T_0$ and $c_0$, depending only on $s_1, \ldots, s_n$, such that for all $T \ge T_0$, 
 \[\vert S_f(T,2) \vert \ge c_0 T^{\frac{1}{2n+1}}.\]
\end{theorem}

\subsection{General strategy}
Our strategy is a generalisation of the work of Stewart and Top \cite{ST}. Given a hyperelliptic curve $X$ over $\Q$ with Weierstrass model $y^2 = f(x)$, we view $X$ as a curve over the function field $\Q(t)$ and consider quadratic twists $X_{g(t)}$ of $X$ by polynomials $g(t) \in \mathbb{Z}[t]$ that are not squares in $\overline{\Q}(t)$. We find $g(t) \in \mathbb{Z}[t]$ such that $\rank_{\Q(t)}(J_{X_{g(t)}})$ is large, either by studying the endomorphism ring of the Jacobian via \Cref{ranksandendomorphisms} or by using the following analogue of \cite[Proposition 1]{ST}. 
 
% \begin{theorem}[\Cref{boundmap2}]\label{intro:boundmap2}
% Let $X/\Q$ be a hyperelliptic curve either with an odd-degree model $y^2 = f(x)$, or an even-degree model $y^2=f(x)$ where we assume that the leading coefficient of $f$ is a rational square. Let $g(t) \in \Z[t]$ be a polynomial that is not a square in $\overline{\Q}(t)$, and let $C/\Q$ be the smooth projective curve associated to $s^2 = g(t)$. There exists a canonical homomorphism 
%  \[ \lambda : J_{X_g}(\Q(t)) \to \Mor_{\Q}(C, J_{X}) \to H^0(C, \Omega_C^1). \] 
% \end{theorem}
\begin{theorem}[\Cref{boundmap2}]\label{intro:boundmap2}
Let $X/\Q$ be a hyperelliptic curve with affine model $y^2 = f(x)$. Let $g(t) \in \Q[t]$ be a polynomial that is not a square in $\overline{\Q}(t)$, and let $C/\Q$ be the smooth projective curve with affine model $s^2 = g(t)$. There exists a group homomorphism 
 \[ \lambda : J_{X_g}(\Q(t)) \to \Mor_{\Q}(C, J_{X}) \to H^0(C, \Omega_C^1). \] 
\end{theorem}

Since the Chow trace of $J_{X_{g(t)}}$ over $\Q$ is always trivial by \Cref{chowlemma}, specialising $t \in \Q$ and applying Silverman's specialisation theorem yields a family of quadratic twists over $\Q$ whose Jacobians have $\Q$-rank at least $\rank_{\Q(t)}(J_{X_{g(t)}})$. The lower bound for the number of quadratic twists of rank at least $\rank_{\Q(t)}(J_{X_{g(t)}})$ is then obtained by counting the number of distinct square-free twist parameters produced by specialisation, using binary forms. 

\subsection{Organisation} This paper is organised as follows. In \Cref{background}, we review basic facts on hyperelliptic curves, their twists, specialisation maps, the vanishing of the Chow trace for quadratic twists, and the key binary form counting theorem used throughout the paper. In \Cref{Qt ranks}, we develop the tools needed to obtain lower bounds for the $\Q(t)$-ranks of Jacobians of hyperelliptic curves. In \Cref{sec:genus 2,sec:Palindromic}, we prove our main results on quadratic twists of genus $2$ curves, genus $5$ palindromic curves, and higher-genus curves with permutable roots. Finally, in \Cref{sec:cubtwists}, we construct alternative families of cubic and sextic twists of elliptic curves and discuss how they recover cases of \cite[Theorems 7 and 9]{ST}.

\subsection{Acknowledgements} This paper began at the ``Women in Numbers Europe 5 (WINE5)'' conference. The authors are grateful to the organisers Marcela Hanzer, Borka Jadrijević, Pınar Kılıçer, and Lejla Smajlović, as well as the financial supporters of the conference. The second author would like to thank Damaris Schindler for encouraging participation in WINE5. We thank the anonymous referees for their careful reading of this paper; their many suggestions have improved this paper greatly. 
Throughout the completion of this work, EL was supported by the EPSRC Doctoral Prize fellowship EP/W524335/1 and the extension UKRI3030 hosted at University College London. RPM was supported by NWO grant OCENW.XL21.XL21.011.  

\subsection{Declaration of AI use}
In the preparation of this manuscript, LLMs were used to assist literature searches.
\section{Background and conventions} \label{background} 
\subsection{Hyperelliptic curves}
Let $k$ be a perfect field of characteristic not $2$ and $g \ge 2$ an integer. 
\begin{defn}
 A \textit{hyperelliptic curve} $X$ of genus $g$ defined over $k$ is a smooth projective curve given as a
 sub-variety of the weighted projective space $\mathbb{P}{(1,g+1,1)}$ defined by an equation of the form $y^{2} = F(x,z)$, where $F(x,z) \in k[x,z]$ is a homogeneous polynomial of degree $2g+2$ which is square-free in $\overline{k}[x,z]$. 
 \end{defn}
 Throughout this paper we work with the intersection of such a curve $X$ with a standard affine patch of $\mathbb{P}(1,g+1,1)$ of the form 
\[
 y^{2} = f( x ) \coloneqq F(x,1),
\]
where $f( x ) \in k[ x ]$ has degree $2g+1$ or $2g+2$ and has no repeated roots in $\overline{k}$.

\begin{defn}
The points of a hyperelliptic curve $X$ which do not appear on the affine model are the \textit{points at infinity} of $X$.
\end{defn}
Over $\overline{k}$, the points at infinity correspond to $z=0$. There is a single such point, namely $\infty = ( 1 : 0 :0 ) \in X(k)$, when the degree of $f$ is $2g+1$, and there are two points, $\infty_+ = ( 1 : a :0)$ and $\infty_- = ( 1 : -a:0)$, when the degree of $f$ is $2g+2$, where $a^2 \in k^\times$ is the leading coefficient of $f$.

For the rest of this paper, a hyperelliptic curve will be interpreted as the smooth projective curve defined by an affine equation of the form $y^{2} = f(x)$ along with its points at infinity. See \cite{HyperCurves} for details on the arithmetic of hyperelliptic curves.

\subsection{Twists of hyperelliptic curves} 

\begin{defn}
 Let $X_{/k}$ be a smooth projective curve (not necessarily hyperelliptic). A \textit{twist} of $X_{/k}$ is a smooth projective curve $Y_{/k}$ for which there exists a $\overline{k}$-isomorphism $X \cong_{\overline{k}}Y$. We call a twist \textit{quadratic} if the isomorphism can be defined over a degree two extension of $k$. 
\end{defn}

In the case of hyperelliptic curves, some of their quadratic twists are simple to describe. We consider the following form of quadratic twists of hyperelliptic curves throughout this paper. Let $X$ be a hyperelliptic curve over $\Q$ defined by the affine model $y^2 = f(x)$. Any square-free integer $d \in \Z \setminus \{0\}$ defines a quadratic twist of $X$, namely the hyperelliptic curve with affine model 
\[ X_d : dy^2 = f(x). \] 

\begin{remark}
In the case of elliptic curves, the existence of twists of higher degree is dictated by the presence of extra automorphisms, which can be characterised in terms of the $j$-invariant. For hyperelliptic curves of genus $g \ge 2$, the existence of twists of degree $k \ge 3$ requires extra automorphisms and is more restrictive. For this reason, we focus on the standard quadratic twists $X_d$, which exist for every hyperelliptic curve.
\end{remark}

\subsection{Specialisation results}
Let $X$ be a smooth projective curve of genus $g \ge 1$ over $\Q(t)$ and $J_X$ its Jacobian variety. 

By specialising $t$ to a rational number $t_0 \in \Q$ outside of a finite set of values, we obtain a smooth projective curve $X_{t_0}$ of the same genus over $\Q$, together with a specialisation homomorphism
\[ \sigma_{t_0}: J_X(\Q(t)) \rightarrow J_{X_{t_0}}(\Q) \]
from the group of $\Q(t)$-rational points of $J_X$ to the group of $\Q$-rational points of $J_{X_{t_0}}$, the Jacobian of $X_{t_0}$.

The following is a special case of Silverman's specialisation theorem \cite[Theorem C]{specialisation}.
 \begin{proposition}[{\cite[Theorem C]{specialisation}}]\label{specialisation} Let $X$ and $J_X$ be as above and further assume that $J_X$ has trivial Chow trace over $\Q$. 
Then the map $\sigma_{t_0}$ is injective for all but finitely many rational numbers $t_0$. 
 \end{proposition}
In particular, this gives us a clear strategy for computing lower bounds for the ranks of the Jacobians of the specialised fibres.
 
\begin{corollary} \label{specialisationcor} Let $X$ and $J_X$ be as above and assume that 
$J_X$ has trivial Chow trace over $\Q$. Then, for all but finitely many rational numbers $t_0 \in \Q$, 
 \[\rank_{\Q(t)} (J_{X}) \le \rank_{\Q}( J_{X_{t_0}}).\]
 \end{corollary} 

To apply this result we need to ensure that the Chow trace $\Tr_{\Q(t)/\Q}(J_X)$ is trivial. Recall that the \textit{Chow trace} of an abelian variety $A/\Q(t)$ is a pair $(B, \tau)$ consisting of an abelian variety $B/\Q$ and a homomorphism of abelian varieties $\tau : B_{\Q(t)} \rightarrow A$ defined over $\Q(t)$ satisfying the following universal property: for any abelian variety $C/\Q$ and any homomorphism $\varphi : C_{\Q(t)} \rightarrow A$ defined over $\Q(t)$, there exists a unique homomorphism $\psi : C \rightarrow B$ defined over $\Q$ such that $\varphi = \tau \circ (\psi_{\Q(t)})$. The Chow trace of $A/ \Q(t)$ exists and is unique up to unique isomorphism (see \cite[\S 1]{LN} and \cite[Theorem 20.5 and Remark 20.6]{milne}). In particular, $\Tr_{\Q(t)/\Q}(A) = 0$ if and only if $\Hom_{\Q(t)}(B_{\Q(t)}, A) = 0$ for every abelian variety $B/\Q$.

The Jacobians of all twists over $\Q(t)$ considered in this paper have trivial Chow trace by the following result.

\begin{lemma}\label{chowlemma}
%\hfil
%{\color{red}Check the reference}
\begin{enumerate}
 \item Let $X/ \Q$ be a hyperelliptic curve with affine model $y^2 = f(x)$ and let $g(t) \in \Q(t)^\times$ be a rational function that is not a square in $\overline{\Q}(t)$. Then the Jacobian $J_{X_g}$ of the quadratic twist $X_g/\Q(t)$ has trivial Chow trace over $\Q$. 
 \item Let $k\in\{2,3,4,6\}$. If $E/\Q$ is an elliptic curve and $g(t) \in \Q(t)^\times$ is not a $k$-th power in $\overline{\Q}(t)$, then any $k$-twist $E_g/\Q(t)$ of $E$ by $g(t)$ has trivial Chow trace over $\Q$.
\end{enumerate}
\end{lemma}

\begin{proof}
For~(1), let $J_X$ be the Jacobian of $X$ and $J_{X_g}/\Q(t)$ be the Jacobian of the twist $X_g$. Let $B/\Q$ be the Chow trace of $J_{X_g}$. By definition, it suffices to show that $\Hom_{\Q(t)}(B_{\Q(t)}, J_{X_g}) = 0$.

Let $K = \Q(t)(\sqrt{g(t)})$. Since the hyperelliptic involution acts by $-1$ on $J_X$, the isomorphism $(X_g)_K \xrightarrow{\sim} X_K$ induces an identification
\[
\Hom_{\Q(t)}(B_{\Q(t)}, J_{X_g}) \cong \{ \varphi \in \Hom_K(B_K, (J_X)_K) \mid \sigma(\varphi) = -\varphi \},
\]
where $\sigma \in \Gal(K/\Q(t))$ is such that $\sigma(\sqrt{g(t)}) = -\sqrt{g(t)}$.

By our choice of $g(t)$, $s^2 - g(t)$ is irreducible over $\overline{\Q}(t)$, so $K/\Q$ is a regular extension, and hence
\[
\Hom_\Q(B, J_X) \cong \Hom_K(B_K, (J_X)_K)
\]
by \cite[Corollary 20.4]{milne}. Thus $\sigma$ acts trivially on $\Hom_K(B_K, (J_X)_K)$. Since $\Hom_K(B_K, (J_X)_K)$ is torsion-free, we necessarily have $\Hom_{\Q(t)}(B_{\Q(t)}, J_{X_g}) = 0$.

For (2), let $B/\Q$ be the Chow trace of $E_g$. Fix a root $\gamma$ of $x^k - g(t)$ and set $L = \overline{\Q}(t)(\gamma)$. By our choice of $g(t)$, $L/\overline{\Q}(t)$ is a non-trivial cyclic Galois extension and $L/\overline{\Q}$ is regular. Let $\sigma $ be a generator of $\Gal(L/\overline{\Q}(t))$. Then $\sigma$ acts on $(E_g)_L \xrightarrow{\sim} E_L$ via a non-trivial automorphism $\alpha \in \operatorname{Aut}_{\overline{\Q}}(E_{\overline{\Q}})$. This gives an injection
\[
\Hom_{\Q(t)}(B_{\Q(t)}, E_g) \hookrightarrow \{ \varphi \in \Hom_L(B_L, E_L) \mid \sigma(\varphi) = \alpha \circ \varphi \}.
\]
By the same reason, %\cite[Corollary 20.4]{milne}, 
$\Hom_{\overline{\Q}}(B_{\overline{\Q}}, E_{\overline{\Q}}) \cong \Hom_L(B_L, E_L)$, so $\sigma$ acts trivially on $\Hom_L(B_L, E_L)$ and any such $\varphi$ satisfies $(\alpha - \mathrm{id}) \circ \varphi = 0$. Since $\alpha - \mathrm{id} \in \End_{\overline{\Q}}(E_{\overline{\Q}})$ is a non-zero isogeny and $\Hom_L(B_L, E_L)$ is torsion-free, we conclude that $\Hom_{\Q(t)}(B_{\Q(t)}, E_g) = 0$.
\end{proof}

\subsection{Counting $k$-free integers represented by binary forms} \label{counts}
The following counting result will be used to obtain a lower bound for the number of specialised twists of bounded height whose Jacobians have rank at least the $\Q(t)$-rank of the generic fibre. 

\begin{theorem}[{\cite[Theorem 1]{ST}, \cite[Theorem 1.1]{SX}}]\label{theorem:binaryform}
 Let $F\in\mathbb{Z}[x,y]$ be a binary form with non-zero discriminant and degree $d\geq 3$. Let $k\geq 2$ be an integer and suppose that there is no prime $p$ such that $p^k$ divides $F(a,b)$ for all $(a,b)\in\mathbb{Z}^2$. 
 Let $r$ be the largest degree of an irreducible factor of $F$ over $\Q$, and assume that $k>\min\{\frac{7r}{18},\lceil \frac{r}{2}\rceil-2\}$ (which for $k=2$ is equivalent to $r\leq 6$).
 Then there exist positive constants $T_0$ and $c_0$, depending only on $F$ and $k$, such that for all $T\geq T_0$,
 \[\left|\{h\in\mathbb{Z}: h \text{ is $k$-free},\ |h|\leq T,\ F(x,y)=h\text{ for some }(x,y)\in\mathbb{Z}^2\}\right|\geq c_0 T^{\frac{2}{d}}.\]
\end{theorem}

\section{Ranks of quadratic twists over $\Q(t)$}
\label{Qt ranks}

In this section, for a given hyperelliptic curve $X/\Q$ and a quadratic twist $X_g/\Q(t)$ by a polynomial $g(t) \in \Z[t]$, we construct a homomorphism from the Mordell--Weil group $J_{X_g}(\Q(t))$ to the space of holomorphic differentials of the curve $C/\Q$ defined by $s^2 = g(t)$. Combined with \Cref{specialisationcor,chowlemma}, this will be used to obtain lower bounds for the Mordell--Weil ranks of the specialised twists. 

We start by recalling Stewart and Top's method for computing lower bounds for the $\Q(t)$-ranks of twists of elliptic curves. 

\subsection{Elliptic curves} Let $E/\Q$ be an elliptic curve and let $g(t) \in \mathbb{Q}[t]$ be a polynomial of degree at least $3$ that is not a square in $\overline{\Q}[t]$. Let $E_g/\Q(t)$ be the quadratic twist of $E$ by $g(t)$, and let $C/\Q$ be the smooth projective curve with affine model $s^2 = g(t)$. For any $P = (x(t), y(t)) \in E_g(\Q(t))$, let $\varphi_P \in \Mor_\Q(C,E)$ be the morphism defined over $\Q$ by $\varphi_P(t,s) = (x(t), sy(t))$. Pulling back a non-zero invariant differential $\omega_E$ on $E/\Q$ defines a map 
\[ \lambda : E_g(\Q(t)) \rightarrow H^{0}(C, \Omega_{C}^{1}), \quad P \mapsto \varphi_{P}^{*} \omega_E. \]
\begin{proposition}[{\cite[Proposition 1]{ST}}] \label{boundmap}
The map $\lambda$ is a group homomorphism with finite kernel.
\end{proposition}
This proposition gives a practical method for computing a lower bound for the rank of $E_g(\Q(t))$.

\begin{corollary}\label{ranklowerbound}
 Let $B \subseteq E_g(\Q(t))$ be a finite subset. Then
 %and let $\Tilde{B}$ be the $\Q$-vector subspace of $H^{0}(C, \Omega_C^{1})$ spanned by the images $\lambda(B)$. Then
% \[\rank_{\Q} \Tilde{B} =\rank_{\Q(t)} B \le \rank_{\Q(t)}(E_g).\] {\color{red} What is $\rank_{\Q(t)} B$? } 
\[
\dim_{\Q}\operatorname{span}_{\Q}\lambda(B)\le \rank_{\Q(t)}(E_g).
\]
\end{corollary}
For any finite set $B$ as above, computing $\dim_{\Q}\operatorname{span}_{\Q}\lambda(B)$ %$\rank_{\Q} \Tilde{B}=\dim_{\Q}\text{span}_{\Q}\lambda(B)$ 
is a straightforward linear algebra problem, giving a direct strategy to bound $\rank_{\Q(t)}(E_g)$ from below.

\begin{example}[Quadratic Twists]\label{ex:STquad}
The twists of \Cref{generalquadratictwist} are obtained using the polynomial
 \[ g(t) = a^4(t^2 + 1)^4t^6f(u(t)), \] 
 where $f(x) = x^3 + ax + b$ and $u(t) = \left(- \frac{b}{a}\right) \frac{t^4 + t^2 + 1}{t^4 + t^2}$. Then $P_1 = (u(t), (a^2(t^2 +1)^2t^3)^{-1})$ and $P_2 = (t^2u(t), (a(t^2+1))^{-2})$ are $\Q(t)$-points on $E_g$, and with $\omega_E = \frac{dx}{2y}$ one finds 
 \[ \lambda(P_1) = ab(2t^2+1) \frac{dt}{s} \quad \text{ and } \quad \lambda(P_2) = -ab(t^5 + 2t^3) \frac{dt}{s}. \]
 As these two differentials are linearly independent in $H^0(C, \Omega_C^1)$, it follows from \Cref{ranklowerbound} that $\rank_{\Q(t)}(E_g) \ge 2$. 
\end{example} 

\subsection{Jacobians of hyperelliptic curves} In this subsection we generalise \Cref{boundmap,ranklowerbound} to Jacobians of hyperelliptic curves.

Let $X/\Q$ be a hyperelliptic curve of genus $g \ge 2$ with affine model $y^2 = f(x)$, where $f(x) \in \Q[x]$ is square-free. 
We write $D_{\infty}$ for the degree $2$ divisor $\infty_++\infty_-$ at infinity, where we set $\infty_+ = \infty_- = \infty$ when $\deg f$ is odd.
% When $\deg f$ is odd, we write $\infty \in X(\Q)$ for the unique point at infinity. When $\deg f$ is even, we assume that the leading coefficient of $f$ is a rational square, and we fix one of the two rational points at infinity and denote it by $\infty \in X(\Q)$. 
Let $g(t) \in \Z[t]$ be a polynomial of degree at least 3 and not a square in $\overline{\Q}[t]$, and let $X_g/\Q(t)$ be the quadratic twist of $X$ by $g(t)$. We write $C/\Q$ for the smooth projective curve with affine model $s^2 = g(t)$. 

We aim to give a lower bound for $\rank_{\Q(t)}(J_{X_g})$, and to achieve this we construct a group homomorphism 
\[\lambda: J_{X_g}(\Q(t))\to H^0(C,\Omega_C^1).\]

Let $\iota : (X_g)_{\Q(C)} \xrightarrow{\sim} X_{\Q(C)}$ be the isomorphism over the function field $\Q(C) = \Q(t)(s)$ given by $(x, y) \mapsto (x, sy)$, and fix a point at infinity $\infty_+ \in X(\overline{\Q})$ with Abel--Jacobi embedding $\alpha : X_{\overline{\Q}} \hookrightarrow (J_X)_{\overline{\Q}}$, $Q \mapsto [Q - \infty_+]$.  

By functoriality of the Jacobian \cite[\S 6, pp.~184--185]{MilneJV} and \cite[Theorem 3.1]{milne}, composing the base-change inclusion $J_{X_g}(\Q(t)) \hookrightarrow J_{X_g}(\Q(C))$ with $\iota_* : (J_{X_g})_{\Q(C)} \xrightarrow{\sim} (J_X)_{\Q(C)}$ gives a group homomorphism
\[ \varphi : J_{X_g}(\Q(t)) \to J_X(\Q(C)) \cong \Mor_{\Q}(C, J_X). \]
%{\color{red} For $P\in J_{X_g}(\Q(t))$, let $\phi_P:C\to J_X$ be the unique morphism whose value at the generic point is $\iota_*(P_{\Q(C)})\in J_X(\Q(C))$. By uniqueness, $\varphi_{P+P'}=\varphi_P+\varphi_{P'}$.}

If $D \in J_{X_g}(\Q(t))$ is supported on $\Q(t)$-rational points, we describe this map explicitly as follows. Any $P = (x_P(t), y_P(t)) \in X_g(\Q(t))$ defines a morphism of curves over $\Q$,
\[ \phi_P : C \to X, \quad (t, s) \mapsto (x_P(t), s y_P(t)), \]
and for a divisor class $D = \sum_P n_P [2P - D_\infty]$ supported on $X_g(\Q(t))$ we have over $\overline{\Q}$
\[
\varphi(D) = \sum_P n_P \bigl(2(\alpha \circ \phi_P) + [\infty_+ - \infty_-]\bigr) \in \Mor_{\overline{\Q}}(C_{\overline{\Q}}, (J_X)_{\overline{\Q}}),
\]
where $[\infty_+ - \infty_-]$ denotes the constant morphism to $[\infty_+ - \infty_-] \in J_X(\overline{\Q})$.

Recall that the pullback along $\alpha$ induces an isomorphism \cite[Proposition 2.2]{MilneJV} which is independent of the choice of base point by translation-invariance and hence descends to an isomorphism of $\Q$-vector spaces
\[ \alpha^* : H^0(J_X, \Omega_{J_X}^1) \xrightarrow{\sim} H^0(X, \Omega_X^1), \]
and that translation-invariant differentials $\tilde{\omega} \in H^0(J_X, \Omega_{J_X}^1)$ satisfy $(\psi_1 + \psi_2)^* \tilde{\omega} = \psi_1^* \tilde{\omega} + \psi_2^* \tilde{\omega}$ for all $\psi_1, \psi_2 \in \Mor_{\overline{\Q}}(C_{\overline{\Q}}, (J_X)_{\overline{\Q}})$ \cite[\S 4]{Mumford}.
Let $\{\omega_i = x^i \frac{dx}{y} : i = 0, \dots, g-1\}$ be the standard basis for $H^0(X, \Omega_X^1)$, and let $\tilde{\omega} \in H^0(J_X, \Omega_{J_X}^1)$ be the unique invariant differential such that $\alpha^* \tilde{\omega} = \sum_{i=0}^{g-1} \omega_i$. Pulling back $\tilde{\omega}$ defines a group homomorphism
\[ \Tilde{\lambda} : \Mor_{\Q}(C, J_{X}) \rightarrow H^0(C, \Omega_C^1), \quad \psi \mapsto \psi^*(\tilde{\omega}). \]

Composing $\Tilde{\lambda}$ with $\varphi$ yields a group homomorphism \[ \lambda : J_{X_g}(\Q(t)) \xrightarrow[]{\varphi} \Mor_{\Q}(C, J_{X}) \xrightarrow[]{\Tilde{\lambda}}H^0(C, \Omega_C^1),\] which on divisor classes of the form $\sum_P n_P [2P - D_\infty]$ supported on $X_g(\Q(t))$ is given explicitly by
\begin{equation}\label{eq:subgroup}  \sum_P n_P [2P - D_\infty]\mapsto 2\sum_P n_P \phi_P^*\left( \sum_{i=0}^{g-1} \omega_i\right), 
\end{equation}
and when $\deg f$ is odd, dividing by $2$ gives $\lambda([P - \infty]) = \phi_P^*\left(\sum_{i=0}^{g-1} \omega_i\right)$.
This yields the following analogue of \Cref{boundmap,ranklowerbound}.
\begin{proposition} \label{boundmap2}
With the notation as above, there is a group homomorphism
\[\lambda : J_{X_g}(\Q(t)) \rightarrow H^0(C, \Omega_C^1).\]
The restriction of $\lambda$ to the subgroup generated by divisors supported on $\Q(t)$-rational points of $X_g$ is explicitly given by \eqref{eq:subgroup}. 
\end{proposition}

\begin{corollary}\label{lowerboundHC}
 Let $B \subseteq J_{X_g}(\Q(t))$ be a finite set. Then 
% and let $\Tilde{B}$ be the $\Q$-vector subspace of $H^{0}(C, \Omega_C^{1})$ spanned by $\lambda(B)$.
\[
\dim_{\Q}\operatorname{span}_{\Q}\lambda(B)
\le \rank_{\Q(t)}(J_{X_g}).\]
 \end{corollary}

More generally, any differential $\omega \in H^0(X, \Omega_X^1)$ defines a group homomorphism $\lambda_\omega : J_{X_g}(\Q(t)) \to H^0(C, \Omega_C^1)$ by pulling back the corresponding invariant differential on $J_X$, and \Cref{lowerboundHC} holds for $\lambda_\omega$ because $H^0(C, \Omega_C^1)$ is torsion-free. We take $\omega = \sum_{i=0}^{g-1} \omega_i$ above because including both even and odd powers of $x$ can give points related by involutions such as $x \mapsto -x$ have linearly independent pullbacks (as in \Cref{exam:palin}).

We give two examples illustrating \Cref{lowerboundHC}. Palindromic polynomials will be considered in many examples throughout this paper. We recall their definition here.
\begin{defn}\label{def:palindromic}
 A \textit{palindromic polynomial} over a field $K$ is a polynomial $f(x) \in K[x]$ satisfying 
 \[f(x) = x^{\deg f} f \left(\frac{1}{x} \right).\]
\end{defn}

\begin{example}\label{exam:palin}
Let $h(x)\in \Q[x]$ be a palindromic polynomial of degree $m\geq 2$ with non-zero discriminant, and let $X$ be the hyperelliptic curve of genus $g = 2m-1$ with affine model $y^2 = f(x) \coloneqq h(x^4)$. Then $P_1\coloneqq(t,1)$ and $P_{2}\coloneqq(-t,1)$ are $\Q(t)$-points of $X_{f(t)}$, and
\[\lambda([2P_1 - D_\infty]) = 2(1+t+\dots+t^{g-1})\frac{dt}{s} \quad \text{and} \quad \lambda([2P_2 - D_\infty]) = -2(1-t+t^2-\dots+(-t)^{g-1})\frac{dt}{s}\]
are linearly independent in $H^0(C, \Omega_C^1)$. Thus $\rank_{\Q(t)}(J_{X_{f(t)}}) \ge 2$ by \Cref{lowerboundHC}. The extra symmetry of $y^2 = h(x^4)$ also gives rise to additional quadratic and higher-degree twists.
\end{example}

\begin{example}\label{exam:generic-t}
For any hyperelliptic curve $X/\Q$ of genus $g \ge 2$ with odd-degree model $y^2 = f(x)$, the twist $X_{f(t)}$ contains $P = (t, 1) \in X_{f(t)}(\Q(t))$. Since
 \[
 \lambda([P - \infty]) = \frac{1+t+\dots+t^{g-1}}{s} dt\neq 0,
 \]
\Cref{lowerboundHC} implies that $\rank_{\Q(t)}(J_{X_{f(t)}}) \ge 1$.
\end{example}

\subsection{Ranks and endomorphism rings}

The endomorphism ring of the Jacobian also gives information about the Mordell--Weil rank of quadratic twists over function fields. Let $K$ be a number field, let $X/K$ be a hyperelliptic curve with Jacobian $J_X$, and let $C' \to C$ be a double cover of geometrically connected smooth projective curves over $K$ with Jacobians $J_{C'}$ and $J_C$. Let $\mathcal{X}/K(C)$ denote the quadratic twist of $X \times_K K(C)$ by the quadratic extension $K(C')/K(C)$.

\begin{proposition}[{\cite[Proposition 3.5]{K}, \cite[Proposition 2.3]{RS}, \cite[Corollary 2.3 and Remark 3.2]{Petersen}}] \label{ranksandendomorphisms}
 With the notation above, we have
 \begin{equation}\label{eq:rankend1}
\rank_{K(C)}(J_{\mathcal{X}})=\rank \Hom_{K}(J_{C'},J_{X})-\rank \Hom_{K}(J_{C},J_{X}).
\end{equation}
In particular, when $X : y^2 = f(x)$ and $C'=X \rightarrow C=\mathbb{P}^{1}$ is the hyperelliptic double cover, we have that $\mathcal{X} = X_{f(t)}$ is defined over $K(t)$ and
\begin{equation}\label{eq:rankend2}
\rank_{K(t)}(J_{X_{f(t)}})=\rank \End_{K}(J_{X}).
\end{equation}
\end{proposition}

\section{Quadratic twists of genus 2 curves}\label{sec:genus 2}
In this section, we give analogues of \Cref{QT2} for families of genus $2$ curves. These families and their twists are constructed so that they carry explicit $\Q(t)$-rational points whose linear independence in the Jacobian can be established using the differential map $\lambda$ from the previous section.

% In this section, we give analogues of \Cref{generalquadratictwist}, \Cref{QT2} and \Cref{QT3} for families of genus 2 curves. \textcolor{blue}{These families and their twists are constructed such that they have marked points that can be proved to be linearly independent using the results of the previous section.}

\begin{proposition} \label{rankex1}
Let $X$ be the genus $2$ curve defined over $\Q$ with affine model
\[y^2 = f(x) = x(x-1)(x-a)(x-b)(x -ab),\]
where $a,b \in \Z$, $a \ne b$, $a,b \ne 0,1$, and $ab =c^2$ for some $c \in \Z \setminus \{ \pm 1 \}$. Then the $\Q(t)$-rank of the Jacobian of the $\Q(t)$-quadratic twist $X_{f(t)}$ of $X$ is at least $2$.
\end{proposition}

\begin{proof}
There are two natural $\Q(t)$-rational points on the quadratic twist $X_{f(t)}$:
\[P_1 = \left(t,1 \right) \quad \text{ and } \quad P_2 = \left( \frac{ab}{t}, \frac{c^3}{t^3} \right).\]
With $\omega = \omega_0 + \omega_1 = (1 + x)\frac{dx}{y} \in H^0(X, \Omega_X^1)$, we compute on $C : s^2 = f(t)$ that
\[\lambda([P_1 - \infty]) = \phi_{P_1}^{*}(\omega) = (1+t) \frac{dt}{s} \quad \text{ and } \quad \lambda([P_2 - \infty]) = \phi_{P_2}^{*}(\omega) = - \frac{t + c^2}{c} \frac{dt}{s},\]
which are linearly independent in $H^0(C, \Omega_C^1)$ over $\Q$ since $c \ne \pm 1$. Thus the claim follows from \Cref{lowerboundHC}.
\end{proof}

\begin{theorem} \label{genus2eg1}
 Let $a,b \in \Z$ be such that $a \ne b $, $a,b \ne 0,1$, and $ab =c^2$ for some $c \in \Z \setminus \{ \pm 1 \}$, and define $f(x) = x(x-1)(x-a)(x-b)(x -ab)$. There exist positive constants $T_0$ and $c_0$, depending only on $a$ and $b$, such that for all $T \ge T_0$,
 \[\vert S_f(T,2 ) \vert\ge c_0T^{\frac{1}{3}}.\]
 \end{theorem}

\begin{proof}
As the Chow trace of $J_{X_{f(t)}}$ is trivial by \Cref{chowlemma}, all but finitely many quadratic twists over $\Q$ obtained by specialising the $\Q(t)$-quadratic twist $X_{f(t)}$ have Jacobians with $\Q$-rank at least $2$ by \Cref{specialisationcor} and \Cref{rankex1}. We obtain the lower bound by counting such twists.

Let $F(X, Y)=XY(X-Y)(X-aY)(X-bY)(X-abY)$ be the homogenisation of $f(t)$ to degree $6$. This is a binary form of degree $6$ with non-zero discriminant whose irreducible factors over $\Q$ are all linear. For any prime $p$, we have $v_p(F(1,p)) = 1$, and hence $p^2 \nmid F(1,p)$. Thus there is no prime $p$ with $p^2 \mid F(u,v)$ for all $(u,v) \in \Z^2$, and the claim follows by applying \Cref{theorem:binaryform} with $k=2$ and $d=6$.
\end{proof}

% \begin{proof}
% \textcolor{blue}{As the Chow trace of $J_{X_{f(t)}}$ is trivial by \Cref{chowlemma}, all but finitely many quadratic twists obtained from the $\Q(t)$-quadratic twist $X_{f(t)}$ have Jacobians with $\Q$-rank at least $2$ by \Cref{specialisationcor} and \Cref{rankex1}. We obtain the lower bound by counting such twists.}
% 
% Let $F(X, Y)=XY(X-Y)(X-aY)(X-bY)(X-abY)$ be the homogenisation of $f(t)$ to degree $6$. Note that this is a binary form of degree $6$ with non-zero discriminant whose irreducible factors over $\Q$ are all linear. Let $p$ be a prime. Then we note that $v_p(F(1,p)) = 1$, and hence $p^2 \nmid F(1,p)$.
% Applying \Cref{theorem:binaryform} with $k=2$ and $d=6$, we obtain the required bound.
% \end{proof}

In \Cref{rankex1}, the point $P_2$ arises from the non-hyperelliptic $\Q$-involution $(x,y) \mapsto (ab/x, c^3y/x^3)$ of $X$, which splits $J_X$ up to $\Q$-isogeny into the product of two elliptic curves \cite[Theorem B]{KR}. However, our method in \Cref{Qt ranks} does not require $J_X$ to split.

In the next family, $J_X$ is generically simple over $\Q$, and the points $P_1, P_2 \in X_{f(t^2)}(\Q(t))$ are constructed using the reciprocal symmetry of the roots of $f(x)$ rather than an automorphism of $X$.

Now we consider a three-parameter family of genus $2$ curves defined by palindromic quintics.
\begin{proposition} \label{rankex2}
 Let $a,b,c \in \Z $ be such that $a\neq 0$ and $f(x) = ax^5 + bx^4 + cx^3 + cx^2 + bx +a$ has distinct roots. Let $X$ be the hyperelliptic curve with affine model $y^2 = f(x)$. Then the Jacobian of the $\Q(t)$-quadratic twist $X_{f(t^2)}$ of $X$ has $\Q(t)$-rank at least $2$. 
\end{proposition}

\begin{proof}
Let $P_1 = (t^2,1)$ and $P_2 = (\frac{1}{t^2}, \frac{1}{t^5})$ be two $\Q(t)$-rational points on the quadratic twist $X_{f(t^2)}$, which exist because $f(1/x) = x^{-5} f(x)$. With $\omega = \omega_0 + \omega_1 = (1 + x) \frac{dx}{y} \in H^0(X, \Omega_X^1)$, we find on $C : s^2 = f(t^2)$ that
\[\lambda([P_1 - \infty]) = \phi^*_{P_1}(\omega) = \frac{2t + 2t^3}{s} dt\quad \text{ and } \quad \lambda([P_2 - \infty]) = \phi^*_{P_2}(\omega)= \frac{-2t^2 -2}{s}dt,\]
which are linearly independent over $\Q$. Thus the claim follows from \Cref{lowerboundHC}. 
\end{proof}

\begin{theorem}\label{genus2eg2}
 Let $a,b,c \in \Z$ be such that $a\neq 0$, $a$ is square-free, and $f(x) = ax^5 + bx^4 + cx^3 + cx^2 + bx +a$ has distinct roots. Assume further that $f(x)/(x+1)$ is reducible over $\Q$. Then there exist positive constants $T_0$ and $c_0$, depending only on $a,b,c$, such that for all $ T \ge T_0$,
 \[\vert S_f(T,2) \vert \ge c_0 T^{\frac{1}{5}}.\]
 \end{theorem}
\begin{proof}
Twisting $X$ by $f(t^2)$, we obtain a $\Q(t)$-quadratic twist whose Jacobian has $\Q(t)$-rank at least $2$ by \Cref{rankex2}. By \Cref{specialisationcor} and \Cref{chowlemma}, all but finitely many twists over $\Q$ obtained by specialising $t \in \Q$ have Jacobians with $\Q$-rank at least $2$.

% Twisting $X$ by $f(t^2)$, we obtain a $\Q(t)$-quadratic twist whose Jacobian has $\Q(t)$-rank at least $2$. \textcolor{blue}{Moreover, the Chow trace of this Jacobian is trivial by \Cref{chowlemma}.} Thus, by \Cref{specialisationcor}, all but finitely many twists obtained by specialising have Jacobians with $\Q$-rank at least $2$.

Since $f(x)$ is palindromic of odd degree $5$, we have $f(-1) = 0$, so $x+1$ divides $f(x)$ in $\Z[x]$, and the quotient $f(x)/(x+1)$ is a reciprocal quartic polynomial. By assumption, $f(x)/(x+1)$ is reducible over $\Q$. Since any root $r \ne \pm 1$ of $f$ is accompanied by $1/r$, $f(x)/(x+1)$ factors over $\Q$ into two quadratic polynomials. Consequently, the binary form
\[F(X,Y) = Y^{10}f(X^2/Y^2) = aX^{10} + bX^8Y^2 + c X^6Y^4 + cX^4Y^6 + bX^2Y^8 + aY^{10}\]
of degree $10$ has non-zero discriminant since $f(0) = a \ne 0$ and $f$ is square-free, and its irreducible factors over $\Q$ have degree at most $4$. Moreover, there is no prime $p$ such that $p^2 \mid F(0, 1)=a$ because $a$ is square-free. The theorem now follows from \Cref{theorem:binaryform} with $k=2$ and $d=10$.
\end{proof}

\section{Quadratic twists of palindromic hyperelliptic curves}\label{sec:Palindromic}
In this section, we focus on hyperelliptic curves defined by palindromic polynomials in the sense of \Cref{def:palindromic}. Fix a field $K$ of characteristic $0$. %Fix a field $K$ of characteristic $0$ and {\color{red}Throughout, for an abelian variety $A$ over $K$, we use $\End^0(A)$ to denote $\End(A)\otimes \Q$.}

\subsection{A genus $5$ example}
 Let  $f(x) \in K[x]$  be a palindromic polynomial of degree $m \ge 2$ with non-zero discriminant, and let $X$ be the hyperelliptic curve of genus $2m-1$ with affine model
\[ X : y^2 = f(x^4).\]
Let $F(x,y) \coloneqq y^{2m} f(x^2/y^2)$ and let $p(x) \in K[x]$ be the polynomial of degree $m+1$ satisfying $p(x^2) = (x^2 -1) F(x +1, x-1)$. By the Kani--Rosen relation \cite[Theorem B]{KR}, the Jacobian of $X$ splits over $K$ into four isogeny factors, as shown by Bu\u{g}day and Sadek \cite[Proposition 4.9]{BS}.

\begin{proposition}[{\cite[Proposition 4.9]{BS}}]\label{prop:BSgeneral}
 The Jacobian of $X$ is isogenous over $K$ to the product of Jacobians of curves
\[
 J_{X} \sim_{K} J_{E_1}\times J_{E_2}\times J_{G_1}\times J_{G_2},
\]
where $E_1:y^2=f(x)$, $E_2:y^2=xf(x)$, $G_1:y^2=p(x)$, and $G_2:y^2=xp(x)$ have genera $\lfloor\frac{m-1}{2}\rfloor$, $\lfloor\frac{m}{2}\rfloor$, $\lfloor\frac{m}{2}\rfloor$, and $\lfloor\frac{m+1}{2}\rfloor$, respectively.
\end{proposition}

We focus on the case $m=3$, where $X$ has genus $5$, $E_1, E_2, G_1$ are elliptic curves, and $G_2$ has genus $2$.
\begin{corollary}[{\cite[Example 4.11]{BS}}]\label{cor:BS25}
When $m=3$ and $f(x) = ax^3 + bx^2 + bx +a \in K[x]\setminus K$ has non-zero discriminant, the Jacobian of $X : y^2 = f(x^4)$ is isogenous over $K$ to the product
\[J_{X}\sim_{K} E_1 \times E_2 \times G_1 \times J_{G_2},\]
where 
\begin{align*}
 E_1: y^2&= ax^3+bx^2+bx+a,\\
 E_2: y^2&= x(ax^3+bx^2+bx+a),\\
 G_1: y^2&= 2(a+b)x^4+2(14a-2b)x^3+2(-14a+2b)x+2(-a-b),\\
 G_2: y^2&= x(2(a+b)x^4+2(14a-2b)x^3+2(-14a+2b)x+2(-a-b)).
\end{align*}
\end{corollary}

\begin{proposition}\label{prop:endomorphism}
Let $a,b \in \Q$ be such that $a(b-3a)(a+b) \ne 0$, let $f(x) = ax^3 + bx^2 + bx + a$, and let $X : y^2 = f(x^4)$. Then
\[\rank_{\Q(t)}(J_{X_{f(t^4)}}) = \rank \End_{\Q}(J_X) \ge 6.\]
Moreover, if $\frac{3a-b}{4a} = m^4$ for some $m \in \Q^\times \setminus \{\pm 1\}$, then $J_{G_2}$ splits up to $\Q$-isogeny into the product of two elliptic curves and
\[\rank_{\Q(t)}(J_{X_{f(t^4)}}) = \rank \End_{\Q}(J_X) \ge 7.\]
\end{proposition}

\begin{proof}
Since $f(1/x) = x^{-3}f(x)$, the map $(x,y) \mapsto (1/x, y/x^2)$ defines a $\Q$-isomorphism $E_1 \xrightarrow{\sim} E_2$, so $J_X \sim_{\Q} E_1^2 \times G_1 \times J_{G_2}$ by \Cref{cor:BS25}. By \Cref{ranksandendomorphisms} and Poincar\'e's complete reducibility theorem \cite[\S 19, Theorem 1]{Mumford},
\begin{align*}
 \rank_{\Q(t)}(J_{X_{f(t^4)}}) &= \rank \End_{\Q}(J_X) \\&\ge \rank \mathrm{M}_2(\End_{\Q}(E_1)) + \rank \End_{\Q}(G_1) + \rank \End_{\Q}(J_{G_2}) \ge 4 + 1 + 1 = 6.
\end{align*}

Applying the change of variables $x = \frac{1+t}{1-t}$ and $y = \frac{Y}{(1-t)^3}$ to $G_2 : y^2 = xp(x)$ puts $G_2$ into the biquadratic form
\[Y^2 = 32t(1-t^2)\left(4a + (b-3a)t^2\right) = 128a\,t(1-t^2)\left(1 - \frac{3a-b}{4a}t^2\right).\]
If $\frac{3a-b}{4a} = m^4$ for some $m \in \Q^\times \setminus \{\pm 1\}$, then $G_2 : Y^2 = 128a\,t(1-t^2)(1-m^4t^2)$ admits the non-hyperelliptic $\Q$-involution $(t,Y) \mapsto \left(\frac{1}{m^2t},\ \frac{Y}{m^3t^3}\right)$ swapping the roots $\pm 1$ and $\pm \frac{1}{m^2}$ (compare \Cref{rankex1} and \cite[Example 4.11]{BS}). By \cite[Theorem B]{KR}, $J_{G_2}$ splits over $\Q$ into the product of two elliptic curves, so $\rank \End_\Q(J_{G_2}) \ge 2$ and hence $\rank \End_\Q(J_X) \ge 4 + 1 + 2 = 7$.
\end{proof}

\begin{theorem}\label{prop:palindromic3}
Let $a,b\in\mathbb{Z}$ be such that $a\neq 0$ is square-free and $(b-3a)(a+b)\neq 0$. Let $f(x)=ax^3 + bx^2 + bx +a$ and consider the genus $5$ hyperelliptic curve $X:y^2=f(x^4)$. Suppose that at least one of the following holds:
\begin{enumerate}[(i)]
\item One of $(b-3a)(a+b)$, $-(a+b)a$, $(3a-b)a$ is a rational square and set $r = 6$;
\item $(3a-b)/(4a) = m^4$ for some $m \in \Q^\times \setminus \{\pm 1\}$ and set $r = 7$.
\end{enumerate}
Then there exist positive constants $T_0$ and $c_0$, depending only on $a$ and $b$, such that for all $T \ge T_0$, 
\[
\vert S_{f(x^4)}(T,r)\vert \ge c_0 T^{\frac{1}{6}}.
\]
\end{theorem}

\begin{proof} 
By \Cref{prop:endomorphism,chowlemma,specialisationcor}, all but finitely many quadratic twists over $\Q$ obtained by specialising $X_{f(t^4)}$ have Jacobians with $\Q$-rank at least $r$. Let $F(x,y)=y^{12}f(x^4/y^4) = a(x^4+y^4)(x^8 - \frac{a-b}{a}x^4y^4 + y^8)$, which has degree $12$ and non-zero discriminant $2^{24}a^6 (b-3 a)^{12} (a + b)^4$. Under (i) and (ii), the factor $a(x^8 - \frac{a-b}{a}x^4y^4 + y^8)$ splits over $\Q$ into two quartics:
\begin{itemize}
\item if $(b-3a)(a+b)=\Delta^2$, as $a(x^4-\frac{a-b+\Delta}{2a}y^4)(x^4-\frac{a-b-\Delta}{2a}y^4)$;
\item if $-(a+b)/a = k^2$, as $a(x^4+kx^2y^2-y^4)(x^4-kx^2y^2-y^4)$;
\item if $(3a-b)/a = k^2$, as $a(x^4+kx^2y^2+y^4)(x^4-kx^2y^2+y^4)$.
\end{itemize}
Thus every irreducible factor of $F(x,y)$ over $\Q$ has degree at most $4$. Since $F(0, 1)=a$ is square-free, \Cref{theorem:binaryform} with $k=2$ and $d=12$ yields $\vert S_{f(x^4)}(T,r)\vert \ge c_0 T^{1/6}$.
\end{proof}

For specific values of $a$ and $b$, additional isogenies and complex multiplication among the factors of $J_X$ increase the rank further. We illustrate this for $(a,b) = (1,-33)$.

\begin{proposition}\label{prop:rank13}
 Let $f(x) = x^3 -33x^2 -33x + 1$ and let $X$ be the genus $5$ hyperelliptic curve defined by $y^2=f(x^4)$. Then there exist positive constants $T_0$ and $c_0$ such that for all $T \ge T_0$,
 \[
\vert S_{f(x^4)}(T,11)\vert \ge c_0 T^{\frac{1}{6}}.
\]
\end{proposition}
\begin{proof}
Here $(a,b) = (1,-33)$ satisfies $(3a-b)a = 6^2$. In \Cref{cor:BS25}, the curves $E_1 \cong_{\Q} E_2$ and $G_1$ have LMFDB labels \href{https://www.lmfdb.org/EllipticCurve/Q/576/c/1}{\texttt{576.c1}} and \href{https://www.lmfdb.org/EllipticCurve/Q/576/c/3}{\texttt{576.c3}} and lie in the same $\Q$-isogeny class \texttt{576.c} \cite{lmfdb}, so $J_X \sim_{\Q} E_1^3 \times J_{G_2}$ and $\rank \mathrm{M}_3(\End_{\Q}(E_1)) \ge 9$. Moreover, the curve
\[
G_2 : y^2 = -64x^5 + 160x^4 - 160x^2 + 64x = -32x(x-1)(x+1)(2x-1)(x-2)
\]
has Weierstrass points at $\{0, 1, \infty\}$ and $\{-1, 2, \tfrac{1}{2}\}$, which are permuted in two $3$-cycles by the fractional linear transformation $x \mapsto \frac{x-1}{x}$ (see \cite[p.~644, Classification~(3)]{Igusa}). This lifts to the $\Q$-automorphism $\sigma(x,y) = \left(\frac{x-1}{x}, -\frac{y}{x^3}\right)$ of $G_2$ of order $3$, which induces an automorphism $\sigma_* \in \End_{\Q}(J_{G_2})$ of order $3$ by \cite[Theorem 12.1]{MilneJV}. Thus, $\Z[\sigma_*] \subseteq \End_{\Q}(J_{G_2})$ has $\Z$-rank $2$, so $\rank \End_{\Q}(J_{G_2}) \ge 2$. By \Cref{ranksandendomorphisms} and \cite[\S 19, Theorem 1]{Mumford},
\[
\rank_{\mathbb{Q}(t)} (J_{X_{f(t^4)}})= \rank \End_\Q(J_X) \ge \rank \mathrm{M}_3(\End_{\Q}(E_1)) + \rank \End_\Q(J_{G_2}) \ge 9 + 2 = 11,
\]
and the bound follows as in \Cref{prop:palindromic3}. 
\end{proof}

\subsection{Examples with permutable roots} \label{sec:otherexamples}

In this subsection we focus on hyperelliptic curves defined by polynomials with permutable roots, which were studied in \cite[\S 7]{Petersen}.
\begin{defn}
We say that a polynomial $f(x) \in \Q[x]$ has \textit{permutable roots} if there exists $ \sigma \in\PGL_2(\Q)$ which permutes the roots of $f$ and does not fix $\infty$. 
\end{defn}
\begin{proposition}[{\cite[Theorem~7.4]{Petersen}}]\label{prop:Petersen}
Let $f(x) \in \Q[x]$ be a square-free, monic polynomial of odd degree $d\geq 5$ which has permutable roots with respect to $\sigma \in \PGL_2(\Q)$. Let $X$ be the hyperelliptic curve with affine model $y^2=f(x)$ and write $D(t)$ for the polynomial
\[D(t) = f\left(\cfrac{t^2}{f(\sigma(\infty))}+ \sigma^{-1}(\infty)\right).\]
Then the Jacobian of $X_{D(t)}$ has $\Q(t)$-rank equal to $2 \cdot \rank \End_{\Q}(J_X)$.
\end{proposition}

We apply this to palindromic polynomials of arbitrary odd degree $2n+1$ whose roots all lie in $\Q$.
\begin{theorem}\label{thm:second-pal}
Let $n\geq 2$ be an integer.
 Let $s_1,\dots,s_n$ be distinct integers not equal to $0$ or $\pm 1$ such that $s\coloneqq\prod_{i=1}^{n}s_i$ is square-free and odd, and every prime $p$ dividing $s$ satisfies $p>4n-1$. Let
 \[f(x)= (x+1)(x-s_1)(x-1/s_1)\cdots(x-s_n)(x-1/s_n)\] 
and let $X$ be the hyperelliptic curve of genus $n$ with affine model $y^2 = f(x)$. Then there exist positive constants $T_0$ and $c_0$, depending only on $s_1, \ldots, s_n$, such that for all $T \ge T_0$,
 \[\vert S_f(T,2) \vert \ge c_0 T^{\frac{1}{2n+1}}.\]
 \end{theorem}

 \begin{proof}
 Let $\sigma(x)= 1/x$. This fractional linear transformation permutes the roots of $f$ and satisfies $\sigma(\infty) = \sigma^{-1}(\infty) = 0$ and $f(\sigma(\infty)) = f(0) = 1$. Thus by \Cref{prop:Petersen} with $\sigma$, the Jacobian of the quadratic twist of $X$ by $D(t) = f(t^2)$ has $\Q(t)$-rank equal to $2\cdot \rank \End_{\Q}(J_X)\geq 2$. By \Cref{specialisationcor} and \Cref{chowlemma}, for all but finitely many $t \in \Q$, the specialisations of $X_{D(t)}$ have Jacobians with $\Q$-rank at least $2$. 
 
 To count the distinct square-free twist parameters obtained by specialisation, define the integral binary form of degree $4n+2$:
 \[F(a,b)\coloneqq s^2b^{4n+2}f(a^2/b^2)= s(a^2+b^2)(a^2-s_1b^2)(s_1a^2-b^2)\cdots(a^2-s_nb^2)(s_na^2-b^2).\]
 Specialising $t=a/b$ for $(a,b) \in \Z^2$ with $b \ne 0$, we have $D(a/b) = \frac{F(a,b)}{s^2 b^{4n+2}}$, so $X_{D(a/b)}$ is isomorphic over $\Q$ to $X_{F(a,b)}$. In particular, every square-free integer $d = F(a,b)$ represented by $F$ defines a quadratic twist $X_d$ of $X$.

 We check that $F(a,b)$ satisfies the hypotheses of \Cref{theorem:binaryform} with $k=2$ and degree $4n+2$. First, since $0$ is not a root of $f$ and $f$ has distinct roots, $D(t) = f(t^2)$ has $4n+2$ distinct roots in $\overline{\Q}$, so $F(a,b)$ has non-zero discriminant. Second, every irreducible factor of $F(a,b)$ over $\Q$ has degree at most $2$.

 Finally, we show that there is no prime $p$ such that $p^2\mid F(a,b)$ for all $(a,b) \in \Z^2$. If $p \nmid s$, then $p^2 \nmid F(0,1) = s^2$. Suppose instead that $p\mid s$, and without loss of generality assume $p\mid s_1$. By assumption, $p$ is odd and $p>4n-1$. Since $s$ is square-free, $p\nmid s_2,\dots,s_n$. Pick $u\in\Z$ such that 
 \[u^2\bmod p\notin\{0,-1,s_2,s_2^{-1},\dots,s_n,s_n^{-1}\}\bmod p.\]
 This is possible because there are $(p-1)/2$ non-zero squares in $(\Z/p\Z)^\times$ and $(p-1)/2>2n-1$. With this choice of $u$, we have $p \nmid (u^2+1)$, $p \nmid (u^2-s_1)(s_1u^2-1) \equiv -u^2 \pmod p$, and $p \nmid (u^2-s_i)(s_iu^2-1)$ for all $i \ge 2$. Hence the only factor of $F(u,1)$ divisible by $p$ is the leading constant $s$, which is square-free, so $p^2\nmid F(u,1)$. Applying \Cref{theorem:binaryform} to $F(a,b)$ gives
 \[ \left|\{d\in\mathbb{Z}: d \text{ square-free},\ |d|\leq T,\ F(a,b)=d\text{ for some }(a,b)\in\mathbb{Z}^2\}\right|\gg_{F} T^{\frac{1}{2n+1}},\]
 and therefore $\vert S_f(T,2)\vert \ge c_0 T^{\frac{1}{2n+1}}$ for all $T \ge T_0$.
\end{proof}

\section{Cubic and sextic twists of elliptic curves}\label{sec:cubtwists}
In this section we give alternative proofs of special cases of \cite[Theorems 7 and 9]{ST} by constructing new families of cubic and sextic twists of elliptic curves.

\subsection{Cubic twists of $x^3+y^3=1$}
Let $E: xy(x+y)=1$ be an elliptic curve of $j$-invariant $0$ over $\Q$. For any field $K$ of characteristic $0$ and any $d \in K^\times$, the cubic twist $xy(x+y)=d$ is $3$-isogenous over $K$ to $x^3+y^3=d$, and hence has the same Mordell--Weil rank over $K$ \cite[p.~961]{ST}. A one-parameter family of cubic twists of $E$ of the form $xy(x+y)=m(t)$ was considered in \cite[Theorem 7]{ST}. Their construction relies on the binary form $F(X,Y)=2XY(X-Y)(X+Y)(2X+Y)(X+2Y)$, whose choice is motivated by the work of Igusa \cite[p.~644, Classification~(3)]{Igusa}. 
In this subsection, we revisit this classification and extend their method by constructing a family of binary forms that includes $F(X,Y)$ as a special case and recovers the rank $2$ case of \cite[Theorem 7]{ST}.

We use the following family of polynomials $m_\mu(t)$ which enjoys a rich symmetry under the action of $\PGL_{2}(\mathbb{Q})$:
\[m_{\mu}(t)=\kappa t(t-1)(t-\mu)(t-(2\mu-1))(t-2\mu),\]
where $\mu \in \Q \setminus \{0, \pm 1, 1/2\}$ is a parameter and $\kappa \in \Z\backslash \{0\}$ is chosen so that $m_{\mu}(t)\in \Z[t]$. In \cite[Section 10, p.~962]{ST}, Stewart and Top consider the case $\kappa=4$ and $\mu=-\tfrac{1}{2}$ and obtain an elliptic K3 surface of Picard number $\rho=20$. For general choices of the constants $\kappa$ and $\mu$, we obtain a surface with six bad fibres of type IV. 
We study the associated one-parameter family of curves
\[
C_{\mu}: s^3=m_{\mu}(t), \quad \mu \in \Q\setminus\{0, \pm 1, 1/2\}.
\]
The curve $C_\mu$ admits the two involutions
\begin{align*}
 \sigma_{1}(t,s) & = \left(\frac{1-t}{1-\mu^{-1}t},\ \frac{\mu(\mu-1)}{(\mu-t)^2} \cdot s \right), \\
 \sigma_{3}(t,s) &= \left(\frac{t-(2\mu-1)}{ \mu^{-1}t -1},\ -\frac{\mu(\mu-1)}{(t-\mu)^2}\cdot s \right),
\end{align*}
which recover the involutions in \cite[p.~962]{ST} when $\mu=-1/2$.

We choose the following basis for the space $H^0(C_\mu, \Omega_{C_\mu}^1)$ of holomorphic differentials on $C_{\mu}$:
\begin{align*}
 \omega_1&=\frac{dt}{s}, & \omega_2&=\left(\frac{1}{\mu}t^2-2t+1\right) \frac{dt}{s^2}, \\
 \omega_3&= (t^2-2t+(2\mu-1))\frac{dt}{s^2}, &\omega_4&= \left(\frac{1}{\mu} t^2-2t+(2\mu-1)\right)\frac{dt}{s^2}.
\end{align*}
With respect to the standard basis $\{ \frac{dt}{s},\frac{dt}{s^2},\frac{tdt}{s^2},\frac{t^2dt}{s^2}\}$, the forms $\omega_{1}, \ldots, \omega_4$ are related by a matrix of non-zero determinant since $\mu\neq 0, \pm 1, 1/2$, and hence are linearly independent. A direct computation shows that the subspaces of holomorphic differentials invariant under $\sigma_1^*$ and $\sigma_3^*$ are one-dimensional, generated by $\omega_2$ and $\omega_4$, respectively. Therefore, the quotient curves $E_1 \coloneqq C_\mu/\langle\sigma_1\rangle$ and $E_3 \coloneqq C_\mu/\langle\sigma_3\rangle$ both have genus one. 

We now give explicit equations and quotient morphisms for these elliptic curves:
\begin{enumerate}
 \item Note that 
 $x_0\coloneqq x_0(s, t)=\frac{t(t-1)}{s}$ and $y_0\coloneqq y_0(s, t)=\frac{-(t-(2\mu-1))(t-2\mu)}{s}$ are invariant under $\sigma_1$. 
 Moreover, since
 \[
 x_0+y_0=2(2\mu-1)\frac{t-\mu}{s},
 \]
 the point $(x_0, y_0)$ satisfies the defining equation of $E_1$:
 \[
 xy(x+y)=-\frac{2(2\mu-1)}{\kappa}.
 \]
 
 \item Note that $x_0\coloneqq x_0(s, t)=\frac{1-\mu^{-1}t}{s}$ and $y_0\coloneqq y_0(s, t)=\frac{(t-1)(t-2\mu)}{s}$ are invariant under $\sigma_3$. 
Since $-2\mu x_0 = \frac{2(t-\mu)}{s}$ and
 \[
 -2\mu x_0+y_0=\frac{t(t-(2\mu-1))}{s},
 \]
 the point $(-2\mu x_0, y_0)$ satisfies the defining equation of $E_3$:
 \[
 xy(x+y)=\frac{2}{\kappa}.
 \]
\end{enumerate}

We take $\mu \in \Q \setminus \{0, \pm 1, 1/2\}$ such that $2\mu-1 \in (\Q^\times)^3$, and hence $-(2\mu-1) \in (\Q^\times)^3$. Then $E_1$ and $E_3$ are isomorphic over $\Q$. Furthermore, choosing $\kappa \in \Q^\times$ such that $2/\kappa \in (\Q^\times)^3$ ensures that $E_1\simeq E_3\simeq E$ over $\Q$. 
 
 As a consequence, the quotient morphisms $(x(t) / s, y(t) / s)$ induce two morphisms  $C_\mu \to E$ over $\Q$ whose pullbacks of the invariant differential $\omega_E$ of $E$ to $H^0(C_\mu, \Omega_{C_\mu}^1)$ are non-zero multiples of $\omega_2$ and $\omega_4$, and hence are linearly independent. Therefore, the $\Q(t)$-rank of the elliptic curve $xy(x+y)=m_\mu(t)$, and thus of $x^3+y^3=m_\mu(t)$, is at least $2$ by \cite[Proposition 1]{ST}.

We thus obtain an alternative family proving the rank $2$ case of \cite[Theorem 7]{ST}.
\begin{proposition}
For $d\in \Z \setminus \{0\}$, let $E_d: x^3+y^3=d$. There exist positive constants $T_0$ and $c_0$ such that for all $T \ge T_0$,
\[
\vert\{d \in \Z: d \text{ cube-free},\ |d|\leq T,\ \rank_{\Q} (E_d)\geq 2 \}\vert\ge c_0T^{\frac{1}{3}}.
\] 
\end{proposition}
\begin{proof}
 Fix $\mu \in \Q \setminus \{0, \pm 1, 1/2\}$ with $2\mu-1 \in (\Q^\times)^3$ and $\kappa \in \Q^\times$ with $2/\kappa \in (\Q^\times)^3$ such that the binary form
 \[
 F_{\kappa, \mu}(X, Y)\coloneqq \kappa XY(X-Y)(X-\mu Y)(X-(2\mu-1)Y)(X-2\mu Y) \in \Z[X,Y]
 \]
 has no prime $p$ with $p^3 \mid F_{\kappa,\mu}(u,v)$ for all $(u,v) \in \Z^2$. By \Cref{chowlemma}, the cubic twist $x^3+y^3=m_\mu(t)$ over $\Q(t)$ has trivial Chow trace over $\Q$. Since $F_{\kappa,\mu}$ has degree $6$ and splits into linear factors over $\Q$, applying \Cref{theorem:binaryform} with $k=3$ and $d=6$ together with \Cref{specialisationcor} yields the stated lower bound.
\end{proof}

\subsection{Sextic twists of elliptic curves $y^2=x^3+1$} 

In \cite[Theorems 1.1 and 1.3]{DN} and \cite[Proposition 2.11]{KL}, the authors proved that under suitable conditions on $A, B \in \mathbb{Q}^\times$, the $\Q(t)$-rank of \[E_{A,B}: y^2=x^3+At^6+B\] is $2$ or $3$. Following \cite[Proposition 2.11]{KL}, we know that $\rank_{\Q(t)} (E_{A,B})\leq 3$, with the following explicit criterion for when the $\Q(t)$-rank of $E_{A,B}$ is $2$ or $3$.
\begin{proposition}[{\cite[Proposition 2.11]{KL}}]\label{prop:KLrank23}
Let $A, B \in \mathbb{Q}^\times$, and denote by $\overline{A}$ and $\overline{B}$ the images of $A$ and $B$ in $\Q^\times/(\Q^\times)^6$. Then:
\begin{enumerate}
\item $\rank_{\Q(t)} (E_{A,B})=3$ if and only if $(\overline{A},\overline{B})$ or $(\overline{B},\overline{A})\in \{1,-3^3\}\times \{2^4,-2^43^3 \}$.
\item $\rank_{\Q(t)} (E_{A,B})=2$ if and only if $(\overline{A},\overline{B}),\ (\overline{B},\overline{A})\notin \{1,(-3)^3\}\times \{2^4,-2^43^3 \}$ and one of
\begin{enumerate}
\item $B\in\{1,-3\}(\Q^\times)^2$ and $\overline{A}\overline{B}\in \{2^4,-2^43^3\}$;
\item $A\in\{1,-3\}(\Q^\times)^2$ and $\overline{A}\overline{B}\in \{2^4,-2^43^3\}$;
\item $\overline{A}\in \{2^4, -2^43^3 \}$ and $B\in(\Q^\times)^3$;
\item $\overline{B}\in \{2^4, -2^43^3 \}$ and $A\in(\Q^\times)^3$;
\item $\overline{A},\overline{B} \in \{1,-3^3\}$
\end{enumerate}
holds.
\end{enumerate}
\end{proposition}

The next proposition provides a lower bound for the number of sextic twists $E_d$ of $E:y^2=x^3+1$ with Mordell--Weil rank at least $3$. This gives an alternative family of twists recovering the rank $3$ bound of \cite[Theorem 9]{ST}.

\begin{proposition}
 For any non-zero integer $d$, define the elliptic curve $E_d: y^2=x^3+d$. There exist positive constants $T_0$ and $c_0$ such that for all $T \ge T_0$,
 \[
 \vert\{d \in \Z: d \text{ sixth-power-free},\ |d|\leq T,\ \rank_{\Q} (E_d)\geq 3\}\vert\ge c_0T^{\frac{1}{3}}.
 \]
\end{proposition}
\begin{proof}
By \Cref{prop:KLrank23}, we may fix sixth-power-free integers $A, B \neq 0$, such as $A = 1$ and $B = 16$, so that $E_{A,B}:y^2=x^3+At^6+B$ has $\rank_{\Q(t)} (E_{A,B})=3$. By \Cref{chowlemma}, $E_{A,B}/\Q(t)$ has trivial Chow trace over $\Q$.
Specialising $E_{A,B}$ at $t=X/Y$ for coprime integers $X,Y$ with $Y \neq 0$ and rescaling $(x,y) \mapsto (x/Y^2, y/Y^3)$ gives the elliptic curve $y^2=x^3+AX^6+BY^6$ over $\Q$. Let $F(X, Y)=AX^6+BY^6$. Since $A = F(1,0) = 1$, no prime $p$ satisfies $p^6 \mid (AX^6+BY^6)$ for all $(X,Y) \in \Z^2$. Applying \Cref{theorem:binaryform} to $F(X, Y)$ with $k=6$ and $d=6$ together with \Cref{specialisationcor} yields the result.
\end{proof}

% The next proposition provides a lower bound on the number of sextic twists of $E:y^2=x^3+1$ with Mordell-Weil rank is at least 3. This result gives a different family of twists and provides an alternative approach to recover a special case of \cite[Theorem 9]{ST}.
% 
% \begin{proposition}
% For any non-zero integer $d$, define the elliptic curve $E_d: y^2=x^3+d$. There are positive constants $C_0$ and $c$ such that for all real numbers $T$ with $T \ge C_0$,
% \[
% \vert\{d \in \Z: d \text{ sixth-power-free},\ |d|\leq T,\ \rank_{\Q} E_d \ge 3\}\vert>cT^{\frac{1}{3}}.
% \]
% \end{proposition}
% \begin{proof}
% By the previous proposition, we can appropriately fix the sixth-power-free non-zero integers $A, B$ so that the elliptic curve $E_{A, B}:y^2=x^3+At^6+B$ satisfies $\rank_{\Q(t)} E_{A,B}=3$. 
% Specialising the curve at $t=X/Y$ and rescaling the variables gives the elliptic curve $y^2=x^3+AX^6+BY^6$ over $\Q$. Applying \Cref{theorem:binaryform} to $F(X, Y)=AX^6+BY^6$ with $k=6, d=6$ and using \Cref{specialisationcor}, we obtain the required bound.
% \end{proof}

\end{document}